\documentclass[bj,authoryear,noshowframe,noinfoline]{imsart}
\makeatletter\def\journal@name{}\def\journal@url{}\makeatother % arXiv: no journal line
\usepackage{amsmath,amssymb}
\usepackage{tikz}
\startlocaldefs
\providecommand{\bseriesno}[1]{\unskip~#1}
\theoremstyle{plain}
\newtheorem{theorem}{Theorem}
\newtheorem{lemma}{Lemma}
\newtheorem{corollary}{Corollary}
\newtheorem{proposition}{Proposition}
\newtheorem{appprop}{Proposition}[section]
\newcommand{\R}{\mathbb R}
\newcommand{\Q}{\mathbb Q}
\newcommand{\N}{\mathbb N}
\newcommand{\Lio}{\mathcal L}
\newcommand{\dimH}{\operatorname{dim}_{\mathrm H}}
\newcommand{\ind}{\mathbf 1}
\newcommand{\Comp}{\mathrm{COMP}}
\newcommand{\MLR}{\mathrm{MLR}}
\endlocaldefs
\begin{document}
\begin{frontmatter}
\title{Exact exceptional sets in Cover's rationality problem}
\runtitle{Exceptional sets in Cover's rationality problem}
\runauthor{A. Leshem}
\begin{aug}
\author[A]{\fnms{Amir}~\snm{Leshem}\ead[label=e1]{amir.leshem@biu.ac.il}}
\address[A]{Faculty of Engineering, Bar-Ilan University, Ramat-Gan 52900, Israel\printead[presep={,\ }]{e1}}
\end{aug}
\begin{abstract}
Cover showed that one can decide the rationality of a mean from i.i.d.\ observations of finite variance with only finitely many errors almost surely, outside a null set of irrational means. We characterize the sets on which a test can be made to oscillate almost surely while being eventually correct almost surely elsewhere. On a closed parameter domain with the sampling law continuous in total variation, a set of irrational means has this property exactly when adjoining the rational parameters gives a countable intersection of relatively open sets. For exact coin observations and dyadic Gaussian readouts we also obtain the effective version of this criterion. The exceptional set can consist of the Liouville numbers or have measure zero and any prescribed Hausdorff dimension between zero and one. The construction links statistical failure to unbounded difference quotients of generalized Riemann functions. In the coin and Gaussian models the irrational means at which every computable rationality test fails are precisely those admitting rational approximations faster than every computable rate. A measurable rationality test can have precisely this exceptional set, but no computable rationality test can, since every such test also fails at some computable Liouville mean.
\end{abstract}
\begin{keyword}
\kwd{Computability}
\kwd{Cover's theorem}
\kwd{Diophantine approximation}
\kwd{Hausdorff dimension}
\kwd{Liouville numbers}
\kwd{Sequential hypothesis testing}
\end{keyword}
\end{frontmatter}

\section{Introduction}
The possibility of deciding a qualitative property of an unknown mean from an indefinitely growing record of observations is a striking feature of sequential inference. In contrast to a test with a prescribed significance level or a finite stopping time, a decision in the limit may change its verdict arbitrarily often at early times; the requirement is that, almost surely, it eventually makes no further mistakes. In a classical paper, \citet{cover1973} showed that such a procedure can decide the rationality of the mean of independent and identically distributed observations, with the exception of a Lebesgue-null set of irrational means. His motivating discussion included the problem of recognizing mathematical structure in dimensionless physical constants from increasingly accurate measurements. In particular, the question is not whether a finite number of measurements can certify an exact identity, but whether successive measurements permit a sequence of provisional decisions that ultimately agrees with the truth.

Cover's result is surprising because the rational and irrational numbers are both dense. By the criterion of \citet[Theorem~1]{demboPeres1994}, two sets of means can be told apart with finitely many errors almost surely, for all laws with these means and a finite moment of some order $p>1$, exactly when they are contained in disjoint $F_\sigma$ sets, that is, disjoint countable unions of closed sets. Rational and irrational means cannot be separated in this way, because by the Baire category theorem the irrational numbers do not form an $F_\sigma$ set. The same obstruction applies to a single family whose law varies continuously in total variation with the mean, such as the coin, so an exceptional set is unavoidable there as well (Appendix~\ref{sec:category}). The natural question is how much freedom there is in choosing this set. Is it possible to describe the exceptional parameters explicitly, rather than by a summability argument? Can the decision rule be designed so that at each exceptional parameter the decisions oscillate almost surely? And, if the exceptional set can be made very small, in what sense can it be reduced further?

For a coin, the answer has a simple topological form. Adjoin the rational parameters to the proposed set of oscillation. A test with the required behavior exists exactly when this enlarged set is a countable intersection of relatively open sets. The same criterion holds on any closed parameter domain on which the law of one observation varies continuously in total variation.

We write $\N=\{0,1,2,\ldots\}$, $\N^+=\{1,2,\ldots\}$, and $\R$, $\Q$ and $\mathbb Z$ for the real numbers, rationals and integers, respectively. The notation $\ind_A$ denotes the indicator of a set $A$, $\lambda$ denotes Lebesgue measure, and $\dimH A$ denotes Hausdorff dimension. A set is $F_\sigma$ if it is a countable union of closed sets, and $G_\delta$ if it is a countable intersection of open sets. A nowhere dense set has closure with empty interior; a meagre set (of first category) is a countable union of nowhere dense sets, and a comeagre set has meagre complement. These notions are relative to the parameter domain when appropriate.

\citet{kulkarniZeitouni1991} generalized Cover's countable-mean problem to certain uncountable targets and to identification of the components of a decomposition. They described a null bound on the exceptional set through a limsup of neighborhoods and reported earlier work of \citet{koplowitz1977} on exceptional sets. \citet{kulkarniZeitouni1995} later extended this approach to classification of probability measures on compact Polish spaces.
For the coin, \citet[Theorem~2]{koplowitzSteifNerman1995} showed that if a test settles almost surely on the correct decision at every rational parameter, it does so at only a meagre set of irrational parameters. See also \citet[Section~2]{wuSanthanam2024}. \citet{geninKelly2017} provide a topological account of statistical verification and learning in the limit. \citet{wuSanthanam2024} developed a broader framework for prediction with eventually almost-sure correctness, recovering the Dembo--Peres criterion and revisiting Cover's rationality problem. More recently, \citet{boeken2026} examined topological testability with finite-precision observations, and \citet{leshem2026} studied the computability of sequential tests on effectively presented countable mean classes. Here we identify and control the exceptional means of rationality tests.

Cover's decision rule selects the least-indexed candidate in a confidence interval based on the law of the iterated logarithm and accepts it only below a growing complexity threshold. A Borel--Cantelli argument over the parameter space gives a null set containing the failures. Cover's Theorem~2 also gives a general confidence-interval formulation. Our rule lets singleton hypotheses compete with closed sets of irrational means. It uses deterministic radii controlled by Chebyshev's inequality and alternates its verdict at successive record values of the selected index. This last step forces oscillation precisely where all the closed hypotheses eventually drop out, one by one. We obtain an alternative proof of Cover's theorem (Corollary~\ref{cor:cover}) with an explicit exceptional set and no variance estimate. Throughout, a \emph{Cover rationality test} means any rationality test whose exceptional set is null.

The starting point is the observation that an elementary family of functions from classical analysis naturally generates exceptional sets. For a positive function $g$ on the integers, let the generalized Riemann function $R_g$ vanish at the irrationals and take the value $1/g(q)$ at a reduced fraction with denominator $q$. When $g(q)=q^\alpha$, these functions interpolate between the Dirichlet and Riemann (Thomae) functions and their power generalizations. Their continuity and differentiability have long been studied in relation to Diophantine approximation \citep{westfall1909,heuer1965,varona2009,lambyNicolay2026}. Here the singularities of these functions acquire a statistical interpretation: the irrational points where the difference quotients of $R_g$ are unbounded can be made precisely the points where a sequential test fails. The Liouville numbers are the simultaneous singularities for all polynomial scales. We show that they themselves can be the exact exceptional set of a single test. The Diophantine facts we use, including the Jarn\'{\i}k--Besicovitch theorem, Roth's theorem and the differentiability theory of these functions, are classical. What is new is their realization as exact failure sets of statistical tests.

\subsection{Overview of the results}
Our first result (Theorem~\ref{thm:prescription}) gives a construction for any prescribed exceptional set whose complement, after removing the rational means, is a countable union of closed sets. It applies to arbitrary i.i.d. observations with finite second moment, does not require knowledge of the variance, and admits a rational-arithmetic implementation when the closed sets are effectively given. It ensures almost-sure infinite oscillation on the prescribed exceptional set, not merely the absence of a guarantee of correctness. Its selection step, applied to an arbitrary countable set of candidate means, yields Cover's theorem with an explicit null exceptional set (Corollary~\ref{cor:cover}).

\begin{figure}[t]
  \centering
\begin{tikzpicture}[
  x=1cm,y=1cm,
  every node/.style={font=\small,align=center,inner sep=2pt},
  region/.style={draw=black,line width=0.8pt,rounded corners=2.5pt}
]
  % Nested regions, from the largest to the smallest.
  \draw[region,fill=black!2]  (0,0)       rectangle (11.5,5.05);
  \draw[region,fill=black!4]  (0.45,0.5)  rectangle (11.05,4.32);
  \draw[region,fill=black!7]  (0.95,1.37) rectangle (10.55,3.58);
  \draw[region,fill=black!11] (1.5,1.86)  rectangle (10,2.84);

  \node at (5.75,4.69) {Non-Martin-L\"of-random reals ($\MLR^{c}$)};
  \node at (5.75,3.95) {Liouville numbers ($\Lio$)};
  \node at (5.75,3.21) {Noncomputable Liouville numbers
                         ($\Lio\setminus\Comp$)};
  \node[font=\normalsize] at (5.75,2.35) {$\Lio_*$};
  \node at (5.75,0.935) {Computable Liouville numbers
                          ($\Lio\cap\Comp$)};
\end{tikzpicture}
  \caption{Strict inclusions among classes of real numbers. Here $\Comp$ and
    $\MLR$ are the computable and the Martin-L\"of random reals, respectively.
    The Liouville numbers $\Lio$ are the exact exceptional set of a single
    computable test. In the coin and Gaussian dyadic-readout models, $\Lio_*$,
    restricted to the parameter domain, is the intersection of the exceptional
    sets of all computable rationality tests. No computable test attains it,
    since each also fails at some computable Liouville number. All the classes
    shown are Lebesgue-null, and $\Lio$ and its subclasses have Hausdorff
    dimension zero.}
  \label{fig:liouville-hierarchy}
\end{figure}
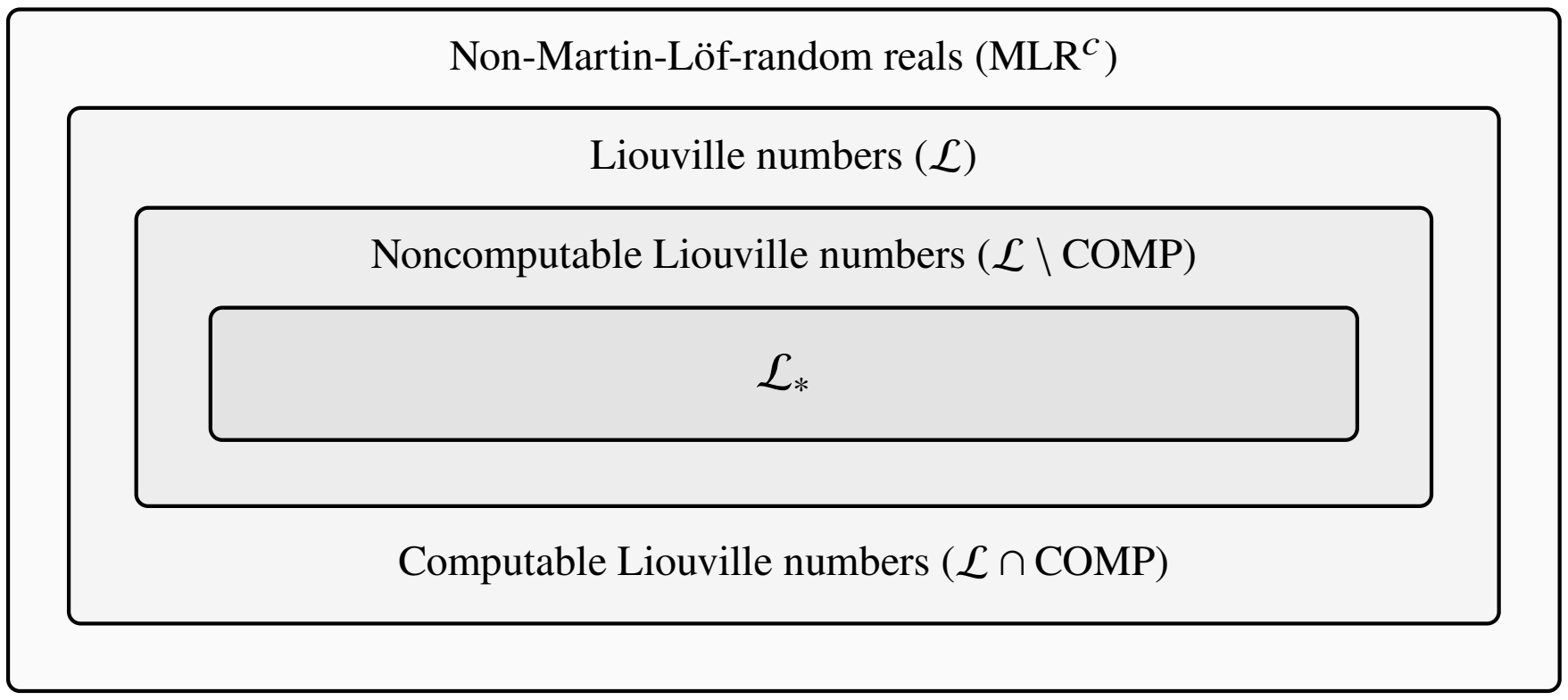

The arithmetic examples in Section~\ref{sec:diophantine} give null exceptional sets of all Hausdorff dimensions from zero to one, including the Liouville numbers at dimension zero. In particular, algebraic irrational means are correctly classified by every test in the power-scale construction with exponent greater than two, as a consequence of Roth's theorem. Strict refinements of the Liouville set are possible even after Hausdorff dimension is zero (Section~\ref{sec:inside}). To describe the limiting class, let $\mathcal G$ be the family of nondecreasing, positive integer-valued total computable functions growing faster than every polynomial. We write $\Lio_*$ for the class that has the following three equivalent descriptions, where fractions are always reduced and the mean lies in the parameter domain of the experiment:
\begin{align}
\text{Diophantine:}\quad &\liminf_{p/q\to x}g(q)|x-p/q|=0\quad\text{for every }g\in\mathcal G;\\
\text{Analytic:}\quad &\text{for every }g\in\mathcal G,\ R_g'(x)\text{ does not exist};\\
\text{Statistical:}\quad &\text{every computable rationality test errs infinitely often a.s. at }x.
\end{align}
Here $x$ is irrational, and the third description is asserted for the Bernoulli and Gaussian dyadic-readout models specified below. In the analytic description one may replace nondifferentiability by unbounded difference quotients for every $g$. The equivalence is not true at a single scale; passing to the whole family is important. The class $\Lio_*$ is comeagre, has Hausdorff dimension zero, and consists solely of noncomputable Liouville numbers. It also has a description in terms of effectively closed sets (Lemma~\ref{lem:pi01}). Figure~\ref{fig:liouville-hierarchy} shows its position among related classes of reals. The inclusions are proved in Section~\ref{sec:computability-randomness}.

Theorem~\ref{thm:oscillation} gives the converse to the construction under continuity in total variation. We detect infinitely many acceptances by considering successively longer blocks of decisions. For exact coin observations and dyadic Gaussian readouts this yields a necessary and sufficient condition for computable realization.

Theorem~\ref{thm:unavoidable} identifies $\Lio_*\cap\Theta$ as the intersection of the exceptional sets of all computable Cover tests in the two models. However, every computable rationality test, and even every uniformly computable sequence of rationality tests, has an additional computable Liouville exceptional mean. Consequently no computable rationality test attains this intersection. The distinction between the existence of a suitable statistical procedure for each individual parameter and the existence of a single procedure successful simultaneously at all those parameters returns us to Cover's physical motivation. It is discussed in Section~\ref{sec:computable}.

\section{Model and exact prescription}
\label{sec:construction}
A Cauchy name for a real $x$ is a sequence of rationals $(a_m)_{m\geq1}$ with $|a_m-x|\leq2^{-m}$. A real is computable if it has a computable Cauchy name. A real-valued function on the positive integers is computable if such rational approximations can be produced uniformly in its integer argument and the requested precision. We use the standard effective encoding of rationals and finite rational strings. Write $\Q^{<\omega}=\bigcup_{n\geq0}\Q^n$ for the set of finite rational strings.

Following \citet{leshem2026}, we allow measurable rational-valued readouts satisfying $|\widetilde X_i-X_i|\leq\varepsilon_i$, where the nonnegative tolerances $\varepsilon_i$ tend to zero and are computable exactly as rationals from $i$. For example, the dyadic readout $\widetilde X_i=2^{-i}\lfloor 2^iX_i\rfloor$ has error less than $2^{-i}$, while exact Bernoulli observations allow $\varepsilon_i=0$. No past readout is revised.

Rational tolerances also suffice when the given error bounds are uniformly computable nonnegative reals $\delta_i\to0$. Compute a rational $a_i$ with $|a_i-\delta_i|\leq2^{-i}$ and set $\varepsilon_i=a_i+2^{-i}$. Then $\delta_i\leq\varepsilon_i\leq\delta_i+2^{1-i}$, so the same readouts remain admissible and $\varepsilon_i\to0$. Write
\begin{equation}\label{eq:eta}
 \bar X_n=\frac1n\sum_{i=1}^nX_i,\qquad
 \overline{\widetilde X}_n=\frac1n\sum_{i=1}^n\widetilde X_i,\qquad
 \eta_n=\frac1n\sum_{i=1}^n\varepsilon_i ,
\end{equation}
for the sample mean, the readout mean and the readout bound. Then $|\overline{\widetilde X}_n-\bar X_n|\leq\eta_n$, the number $\eta_n$ is rational and computable from $n$, and $\eta_n\to0$ because $\varepsilon_i\to0$. A measurable binary sequential test is a sequence of Borel-measurable decision maps on the available finite observation vectors. A computable test is a total computable map $F:\Q^{<\omega}\to\{0,1\}$; write $F_n=F(\widetilde X_1,\ldots,\widetilde X_n)$, with 1 denoting rationality. We use the same notation for a measurable test on the raw real-valued observations, in which case the readout error is zero. A sequence of tests $(F^{(i)})_{i\geq1}$ is uniformly computable if $(i,w)\mapsto F^{(i)}(w)$ is total computable for $i\geq1$ and $w\in\Q^{<\omega}$.

An \emph{observation model} consists of a set $\Theta\subseteq\R$ of possible means; for each $\mu\in\Theta$, a law $P^{(1)}_\mu$ on $\R$ with mean $\mu$ and finite second moment; and a parameter-independent, nonanticipating readout rule within the tolerances above. Thus the first $n$ readouts are obtained from the first $n$ observations by a measurable transformation, or more generally by a parameter-independent Markov kernel. We write $\Pr_\mu$ for the joint law of the observations and readouts when $X_1,X_2,\ldots$ are i.i.d.\ with law $P^{(1)}_\mu$. In Cover's coin experiment, for example, $\Theta=[0,1]$ and $P^{(1)}_\mu$ is the Bernoulli law with parameter $\mu$. The correct answer at $\mu$ is $\ind_{\Q}(\mu)$, which is $1$ if $\mu$ is rational and $0$ otherwise. The \emph{exceptional set} of a test $F$ in a given observation model is the set of means at which $F$ fails to settle on the correct answer with probability one:
\begin{equation}\label{eq:EF}
 E(F)=\Bigl\{\mu\in\Theta:\ \Pr_\mu\Bigl(\lim_{n\to\infty}F_n=\ind_{\Q}(\mu)\Bigr)<1\Bigr\}.
\end{equation}
Its elements are the \emph{exceptional means}. Write $P_n(\mu)=\Pr_\mu(F_n=1)$ for the probability of acceptance at time $n$. A \emph{rationality test} is a test with no rational exceptional means. A \emph{Cover rationality test} is a rationality test whose exceptional set is Lebesgue-null.

A set is effectively open if it is a computably enumerable union of rational open intervals, and effectively closed if its complement is effectively open. A sequence of sets is uniformly effectively open, or uniformly effectively closed, if these enumerations are uniform in the index. An effectively $F_\sigma$ set is a union of a uniformly effectively closed sequence. The following refines closed-set separation by prescribing oscillation outside the hypotheses.

\begin{theorem}\label{thm:prescription}
Let $(K_i)_{i\geq1}$ be a sequence of sets closed in $\R$ with $K_i\cap\Q=\varnothing$ for every $i$, and put
\begin{equation}\label{eq:E}
 E=\R\setminus\left(\Q\cup\bigcup_{i\geq1}K_i\right).
\end{equation}
For each fixed tolerance sequence as above, there exists a measurable binary sequential test such that, for every i.i.d. sampling law of finite second moment and every readout sequence within the tolerances above, almost surely
\begin{equation}\label{eq:trichotomy}
\begin{cases}
 F_n\to1,&\mu\in\Q,\\
 F_n\to0,&\mu\in\R\setminus(\Q\cup E),\\
 \liminf_nF_n=0,\quad\limsup_nF_n=1,&\mu\in E.
\end{cases}
\end{equation}
If the sequence is uniformly effectively closed, the test can be chosen computable. Consequently, in every observation model with these tolerances the test has exceptional set $E(F)=E\cap\Theta$ in the sense of \eqref{eq:EF}. In particular, if $E$ is null, the test is a Cover rationality test with exact exceptional set $E\cap\Theta$.
\end{theorem}
\begin{proof}
\emph{The measurable test.} Fix a computable one-to-one enumeration $(r_i)_{i\geq1}$ of $\Q$. Interleave the singletons $\{r_i\}$ and the sets $K_i$ in a single sequence of closed hypotheses $(C_i)_{i\geq1}$, assigning the label $b_i=1$ to a rational candidate singleton and $b_i=0$ to a set from $(K_i)$, according to its place in the interleaving.

At stage $j$ use $n_j=j^4$ samples and the closed interval
\begin{equation}
 I_j=[\overline{\widetilde X}_{n_j}-\rho_j,\overline{\widetilde X}_{n_j}+\rho_j],\qquad
 \rho_j=j^{-1}+\eta_{n_j},
\end{equation}
with the readout mean and the readout bound $\eta_n$ of \eqref{eq:eta}; for a test on the raw observations, $\eta_n=0$.
Chebyshev's inequality gives $\Pr(|\bar X_{n_j}-\mu|>j^{-1})\leq\operatorname{Var}(X_1)/j^2$. Since $|\overline{\widetilde X}_{n_j}-\bar X_{n_j}|\leq\eta_{n_j}$, the Borel--Cantelli lemma shows that, almost surely, $\mu\in I_j$ for all large $j$; moreover $\operatorname{diam}(I_j)\to0$. For each fixed sampling law and admissible readout rule, call this probability-one event $\Omega_0$. Define the selected index
\begin{equation}\label{eq:h}
 h_j=\min\bigl(\{i\leq j:I_j\cap C_i\ne\varnothing\}\cup\{j+1\}\bigr).
\end{equation}
This selection step adapts the construction in the proof of Lemma~3 of \citet{demboPeres1994}. They compare the first compatible indices in two lists of closed sets. We interleave the lists, search a finite prefix and retain the index itself to detect new records. A related least-index rule appears in \citet[Section~3, Theorem~2]{kulkarniZeitouni1991} for pairwise positively separated components.

The value $j+1$ is a sentinel indicating that none of the first $j$ hypotheses is compatible with $I_j$. Since $I_j\cap C_i\ne\varnothing$ if and only if $\operatorname{dist}(\overline{\widetilde X}_{n_j},C_i)\leq\rho_j$, with distance to the empty set infinite, and distance to a closed set is continuous, $h_j$ is a measurable function of the data.

On $\Omega_0$ the index behaves as follows. If $\mu\in C_i$, then $I_j\cap C_i\ne\varnothing$ for all large $j$, because $\mu\in I_j$. If $\mu\notin C_i$, then $\operatorname{dist}(\mu,C_i)>0$ because $C_i$ is closed, so $I_j\cap C_i=\varnothing$ for all large $j$, because $\mu\in I_j$ and $\operatorname{diam}(I_j)\to0$. Consequently, if $\mu\notin E$, then $h_j$ is eventually equal to $h^*$, the least index $i$ with $\mu\in C_i$. If $\mu\in E$, every fixed index is eventually excluded, so $h_j\to\infty$.

Set $M_0=v_0=0$ and let
\begin{equation}
 u_j=\ind\{h_j>M_{j-1}\},\qquad M_j=\max(M_{j-1},h_j),\qquad v_j=v_{j-1}+u_j.
\end{equation}
At stage $j$ output
\begin{equation}\label{eq:rule}
 F_{n_j}=\begin{cases}
 v_j\bmod2,&u_j=1,\\
 b_{h_j},&u_j=0,
 \end{cases}
\end{equation}
and hold the output until the next stage. Since $h_k\leq k+1\leq j$ for $k<j$, we have $M_{j-1}\leq j$, so the sentinel $h_j=j+1$ always produces a record and the output is well defined. If $h_j$ stabilizes at $h^*$, only finitely many records occur and the output is eventually $b_{h^*}$, which is $1$ for a rational mean and $0$ for a mean in some $K_i$. If $h_j\to\infty$, records occur infinitely often and the outputs at successive records alternate between $0$ and $1$. This proves \eqref{eq:trichotomy}.

\emph{The computable test.} Suppose now that $(K_i)$ is uniformly effectively closed. By \eqref{eq:eta}, both $\overline{\widetilde X}_{n_j}$ and $\eta_{n_j}$ are finite averages of rationals, the former supplied by the readouts and the latter by the fixed tolerance sequence. Thus $\rho_j=1/j+\eta_{n_j}$ and the two endpoints $\overline{\widetilde X}_{n_j}\pm\rho_j$ of $I_j$ can be computed exactly by rational arithmetic.

For each $i$ and $j$ let $C_i^{(j)}$ be the complement of the rational open intervals enumerated for $\R\setminus C_i$ within the first $j$ computation steps; for a rational candidate singleton take its exact singleton as $C_i^{(j)}$. Each $C_i^{(j)}$ is a finite union of closed intervals with rational finite endpoints (possibly empty, unbounded or degenerate), and $C_i^{(j)}\supseteq C_i^{(j+1)}$ with $\bigcap_jC_i^{(j)}=C_i$. Replace $C_i$ by $C_i^{(j)}$ in \eqref{eq:h}. Whether $I_j\cap C_i^{(j)}\ne\varnothing$ is decided by finitely many rational comparisons, so the selected index, the record variables and the output are total computable functions of the readouts. Set $F(\varnothing)=0$ for the empty input. The test is thus a total computable map on all finite strings of rationals, including strings that no admissible readout rule can produce. The analysis on $\Omega_0$ is unchanged. If $\mu\in C_i$, then $\mu\in C_i^{(j)}$ for every $j$, so $i$ is eventually compatible. If $\mu\notin C_i$, there is $J$ with $\mu\notin C_i^{(J)}$; this set is closed and contains $C_i^{(j)}$ for $j\geq J$, so $i$ is eventually excluded. Hence the computable test satisfies \eqref{eq:trichotomy} as well.
\end{proof}

\subsection{Exactness and the role of the confidence intervals}
The proof separates the estimation problem from the problem of selecting among closed hypotheses. The only stochastic input is a sequence of intervals that eventually covers the mean and whose diameter tends to zero. Neither a known sampling variance nor a uniform rate of convergence is needed. In particular, the sampling schedule $j^4$ is merely convenient. A more general schedule works whenever the probabilities of failure of coverage at the selected times are summable and the interval diameters tend to zero. Fixed readout errors are included in the interval radius, so no additional precision of an earlier observation is needed. This is important for the algorithmic results later in the paper.

The two sets of means $\Q$ and $\bigcup_i K_i$ are disjoint $F_\sigma$ sets. The discernibility criterion of \citet{demboPeres1994} therefore gives eventual correctness on both for exact observations, leaving the behavior on $E$ unspecified. In \eqref{eq:rule} the record decisions override the eventual label only finitely often off $E$. On $E$ the selected index tends to infinity, so these decisions force almost-sure oscillation.

\citet[Theorem~1]{kulkarniZeitouni1991} bound the exceptional set by a null limsup set. In the formulation of \citet[Section~2]{kulkarniZeitouni1995} the outcome on the exceptional set is likewise unspecified. For an enumeration of the rationals in the unit interval, \citet[Section~2]{wuSanthanam2024} use the same radii $2^{-i}/k$ as Corollary~\ref{cor:cover} to obtain a full-measure set of guaranteed success for the coin. The record rule makes the exceptional set exact for every finite-second-moment sampling law.

\subsection{An alternative proof of Cover's theorem}
The selection step in the proof of Theorem~\ref{thm:prescription} does not use the arithmetic of $\Q$, and it identifies the candidate as well as deciding membership. Applied to an arbitrary countable set of candidate means, it gives Cover's countable-mean theorem \citep{cover1973} with an explicit exceptional set.

\begin{corollary}[Cover's theorem]\label{cor:cover}
Let $S=\{s_1,s_2,\ldots\}\subseteq\R$ be countably infinite, with distinct $s_i$, and put
\begin{equation}
 N_S=\Bigl(\bigcap_{k\geq1}\bigcup_{i\geq1}\bigl(s_i-2^{-i}/k,\ s_i+2^{-i}/k\bigr)\Bigr)\setminus S .
\end{equation}
There is a measurable sequential identifier $\iota_n\in\{0,1,2,\ldots\}$ such that, for every i.i.d. sampling law of finite second moment with mean $\mu$ and every readout sequence within the tolerances above, almost surely $\iota_n=i$ for all large $n$ if $\mu=s_i$, and $\iota_n=0$ for all large $n$ if $\mu\notin S\cup N_S$. The set $N_S$ is a Lebesgue-null $G_\delta$ set that does not depend on the sampling law. Moreover, the identifier can be chosen so that, for every $\mu\in N_S$, both $\iota_n=0$ and $\iota_n=1$ occur infinitely often almost surely (where $1$ denotes the first candidate). For $S=\Q$, the indicator $\ind\{\iota_n\geq1\}$ is then a Cover rationality test with exact exceptional set $N_S\cap\Theta$ in any observation model.
\end{corollary}
\begin{proof}
For $k\geq1$ let $K_k=\R\setminus\bigcup_i(s_i-2^{-i}/k,s_i+2^{-i}/k)$. Each $K_k$ is closed and disjoint from $S$, and $\R\setminus\bigl(S\cup\bigcup_kK_k\bigr)=N_S$. Since the open union defining $K_k$ has Lebesgue measure at most $\sum_i2\cdot2^{-i}/k=2/k$, the set $N_S$ is null; it is a $G_\delta$ because each neighborhood union is open and the countable set $S$ is $F_\sigma$. Interleave the singletons $\{s_i\}$ and the sets $K_k$ as in the proof of Theorem~\ref{thm:prescription}, form the same intervals $I_j$ and the same index $h_j$, and output $\iota_{n_j}=i$ if $h_j\leq j$ and the selected hypothesis is the candidate singleton $\{s_i\}$, and $\iota_{n_j}=0$ otherwise, including the sentinel value $h_j=j+1$; hold the output between stages. First consider this identifier without the record rule. On the probability-one event of that proof, $h_j$ stabilizes at the first index whose set contains $\mu$ whenever $\mu\in S\cup\bigcup_kK_k$. If $\mu=s_i$, this is the singleton $\{s_i\}$, since the $s_i$ are distinct and every $K_k$ misses $S$. If $\mu\notin S\cup N_S$, then $\mu$ lies in some $K_k$ and in no singleton, so the stable index belongs to a closed set and the output is eventually $0$. Finally, introduce $M_j$, $u_j$ and $v_j$ exactly as in the proof of Theorem~\ref{thm:prescription}. At a record ($u_j=1$), override the identifier with $v_j\bmod 2$; otherwise use the output just described. At means in $S\cup\bigcup_k K_k$, the index stabilizes and hence the override occurs only finitely often. At each mean in $N_S$, $h_j\to\infty$, so records occur infinitely often and the identifier takes both values $0$ and $1$ infinitely often almost surely. The label of a closed hypothesis is assigned by its place in the interleaving, not by its set-theoretic form. For a finite nonempty candidate set, the same proof uses finite neighborhood unions and gives an empty exceptional set; the empty candidate set is trivial.
\end{proof}

This proof differs from Cover's in its decision sequence, not only in its analysis. Cover's identifier compares the sample mean with the candidates in the order of their indices and imposes a complexity threshold that grows with time; its confidence radius is random, built on the sample variance and the law of the iterated logarithm. Correctness off $S$ then follows from a Borel--Cantelli argument over the parameter space, which bounds the actual failure set by a null limsup set. The alternative confidence-interval formulation in Cover's Theorem 2 already shows that an LIL radius is not essential. In Corollary~\ref{cor:cover} the complexity threshold is replaced by competition between singletons and closed sets of alternatives, the radius is deterministic and only Chebyshev's inequality is used, and the exceptional set $N_S$ is written down explicitly in advance. The closed sets $K_k$ are of the same kind as those of Section~\ref{sec:diophantine}. Define the generalized Riemann function indexed by the enumeration of $S$ by
\begin{equation}
 R_S(x)=\begin{cases}2^{-i},&x=s_i,\\0,&x\notin S.\end{cases}
\end{equation}
It is discontinuous at every point of $S$ and continuous off $S$. The sets $K_k$ are precisely the points where $|R_S(y)-R_S(x)|\leq k|y-x|$ for every $y$. Because $R_S$ is bounded, a finite local Lipschitz bound at a point off $S$ implies a finite global bound. Therefore the exact exceptional set has the analytic description
\begin{equation}\label{eq:countable-analytic}
 N_S=\left\{x\notin S:\limsup_{y\to x,\,y\ne x}
 \frac{|R_S(y)-R_S(x)|}{|y-x|}=\infty\right\}.
\end{equation}
This connection between pointwise regularity and statistical failure thus applies to the full countable-mean problem, before any special arithmetic properties of $\Q$ are invoked. For uniformly computable candidates the singletons and the $K_k$ are uniformly effectively closed. Indeed, intervals with uniformly computable endpoints are effectively open when their endpoints are excluded. The finite approximations of Theorem~\ref{thm:prescription} therefore give a computable identifier without deciding equality with a candidate. See also \citet{leshem2026} for identification up to a null set. The record rule makes $N_S$ the exact exceptional set, with almost-sure oscillation on it.

For $S=\Q$, the null set $N_S$ is comeagre because each $K_k$ is closed and misses the dense set $\Q$. This topological constraint holds for every rationality test on a nondegenerate interval when the sampling law varies continuously in total variation. Indeed, at each mean in a comeagre set the test makes infinitely many errors almost surely (Appendix~\ref{sec:category}). How small, then, can the Hausdorff dimension of an exact exceptional set be?

\section{Generalized Riemann functions and Diophantine exceptional sets}
\label{sec:diophantine}
We now use generalized Riemann functions to construct exact exceptional sets with prescribed Diophantine and geometric properties.

All fractions $p/q$ are reduced, with $q\geq1$. For any function $g:\N^+\to[1,\infty)$, define
\begin{equation}\label{eq:riemann}
 R_g(x)=\begin{cases}1/g(q),&x=p/q,\\0,&x\notin\Q.\end{cases}
\end{equation}
When the scale is given by an explicit expression in $q$, we use that expression as the subscript, writing, for example, $R_{q^\alpha}$ for $R_g$ with $g(q)=q^\alpha$, and similarly for the sets $U_g$ and $K_{g,k}$ defined below. Powers of a scale are taken pointwise, so that $g^2(q)=g(q)^2$.
The family $g(q)=q^\alpha$, $\alpha\geq0$, studied in \citet{westfall1909,heuer1965,varona2009}, interpolates between the Dirichlet ($\alpha=0$) and Riemann (Thomae, $\alpha=1$) functions and their real-power generalizations. For recent results on their pointwise H\"older regularity and multifractal spectrum, see \citet{lambyNicolay2026}. For $\alpha=0$ the function is nowhere continuous; whenever $g(q)\to\infty$ it is continuous precisely at irrational points, because bounded intervals contain finitely many reduced fractions of bounded denominator. At an irrational $x$ its only possible derivative is zero, and differentiability is equivalent to $g(q)|x-p/q|\to\infty$ as $p/q\to x$. Dirichlet's theorem implies nowhere differentiability for $0\leq\alpha\leq2$. For $\alpha>2$, Borel--Cantelli applied to intervals of radius $kq^{-\alpha}$ for every integer $k\geq1$ gives almost-everywhere differentiability.

Computability of the scale $g$ does not imply computability of the discontinuous function $R_g$ as a real-valued function in the sense of computable analysis. For any $g$, consider instead the irrational points with unbounded local difference quotients:
\begin{equation}\label{eq:U}
 U_g=\left\{x\notin\Q:\liminf_{p/q\to x} g(q)|x-p/q|=0\right\}.
\end{equation}
Since $R_g$ is bounded, local boundedness of the difference quotients at an irrational is equivalent to global boundedness. Thus
\begin{equation}\label{eq:K}
 K_{g,k}=\bigcap_{p/q}\{x: |x-p/q|\geq 1/(kg(q))\},\qquad
 U_g=\R\setminus\left(\Q\cup\bigcup_{k\geq1}K_{g,k}\right).
\end{equation}
If $g$ is computable, the $K_{g,k}$ are uniformly effectively closed: enumerate rational open intervals inside the forbidden intervals with computable endpoints. Each $K_{g,k}$ excludes every rational, so is nowhere dense. Hence $U_g$ is a dense $G_\delta$. If $\sum_q q/g(q)<\infty$, it is null by Borel--Cantelli (on each bounded interval there are $O(q)$ centers per denominator). Equivalently, since $R_g$ vanishes at irrationals and is positive at rationals, $K_{g,k}$ is exactly the set of points $x$ at which $R_g$ is pointwise Lipschitz with constant $k$, that is, $|R_g(y)-R_g(x)|\leq k|y-x|$ for all $y$; no rational point qualifies, because $R_g$ is discontinuous there. This observation is the origin of the construction in Theorem~\ref{thm:prescription}: when $g(q)\to\infty$, the rational means are precisely the discontinuities of $R_g$. The closed alternatives are its sets of pointwise Lipschitz regularity, and the exceptional set is the set of irrationals at which its difference quotients are unbounded. Theorem~\ref{thm:prescription} realizes every such $U_g$ as an exact exceptional set, computably when $g$ is computable. Unbounded difference quotients should not be confused with nondifferentiability: bounded quotients need not converge to zero.

\subsection{Power scales and the differentiability transition}
For an irrational $x$ define its irrationality exponent $\omega(x)=\sup\{t: |x-p/q|<q^{-t}\text{ infinitely often}\}$. Dirichlet gives $\omega(x)\geq2$; the Liouville numbers $\Lio$ are those with $\omega(x)=\infty$. Write $W_t$ for the limsup set of intervals of radius $q^{-t}$ about reduced fractions:
\begin{equation}
 W_t=\bigcap_{N\geq1}\bigcup_{q\geq N}\bigcup_{\substack{p\in\mathbb Z\\\gcd(p,q)=1}}
 \left(\frac pq-q^{-t},\frac pq+q^{-t}\right).
\end{equation}
For $t>2$, this is null, comeagre, contains no rational, and by Jarn\'{\i}k--Besicovitch has Hausdorff dimension $2/t$ \citep[Theorem~5.2]{bugeaud2004}. The same holds in every nondegenerate interval $I$. Since $W_t$ is invariant under integer translations, $W_t\cap[0,1]$ has dimension $2/t$. Let $a=c/b$ be rational and $N$ a positive integer with $a+[0,1/N]\subseteq I$. The similarity $\psi(x)=a+x/N$ sends a reduced fraction $p/q$ to a fraction whose reduced denominator lies between $q/(b^2N)$ and $bNq$, so $\psi$ maps $W_{t+\delta}\cap[0,1]$ into $W_t\cap I$ for every $\delta>0$. Hence $2/(t+\delta)\leq\dimH(W_t\cap I)\leq2/t$ for every $\delta>0$. For $g(q)=q^\alpha$, $\alpha>2$, we have $W_{\alpha+\delta}\subseteq U_g\subseteq W_\alpha$ for $\delta>0$. Thus $\dimH U_g=2/\alpha$. Writing $D_\alpha$ for the full nondifferentiability set of $R_{q^\alpha}$, we also have $W_{\alpha+\delta}\subseteq D_\alpha\setminus\Q\subseteq W_{\alpha-\delta}$ for $0<\delta<\alpha-2$. Hence $D_\alpha$ is null, comeagre, and has dimension $2/\alpha$. For $\alpha>2$, the borderline $\omega(x)=\alpha$ cannot be settled from the irrationality exponent alone. To see this more explicitly, we use continued fractions. Set $x_0=x$ and, for $j\geq0$, let $a_j=\lfloor x_j\rfloor$ and $x_{j+1}=1/(x_j-a_j)$. Since $x$ is irrational, $0<x_j-a_j<1$ at every step, so the process never stops; $a_0\in\mathbb Z$ and $a_j\geq1$ for $j\geq1$. The integers $a_j$ are the partial quotients of $x$, and
\begin{equation}
 x=[a_0;a_1,a_2,\dots]=a_0+\cfrac{1}{a_1+\cfrac{1}{a_2+\dotsb}}.
\end{equation}
The convergents $p_j/q_j=[a_0;a_1,\dots,a_j]$ are reduced fractions, with $p_{-1}=1$, $q_{-1}=0$, $p_0=a_0$, $q_0=1$ and
\begin{equation}
 p_{j+1}=a_{j+1}p_j+p_{j-1},\qquad q_{j+1}=a_{j+1}q_j+q_{j-1}.
\end{equation}
They are the best rational approximations to $x$. A large partial quotient $a_{j+1}$ makes $q_{j+1}$ large compared with $q_j$, and then $p_j/q_j$ approximates $x$ unusually well. Precisely, the classical bounds \citep[Corollary~1.4]{bugeaud2004} are
\begin{equation}\label{eq:convergent-bounds}
 \frac{1}{q_j(q_{j+1}+q_j)}<|x-p_j/q_j|<\frac{1}{q_jq_{j+1}}.
\end{equation}
Moreover, by Legendre's criterion \citep[Theorem~1.8]{bugeaud2004}, every reduced fraction $p/q$ that is not a convergent of $x$ satisfies $|x-p/q|\geq1/(2q^2)$.

These facts describe the derivative of $R_{q^\alpha}$ at $x$. Since $R_{q^\alpha}$ vanishes at irrationals and equals $q^{-\alpha}$ at $p/q$, its difference quotients at $x$ are $0$ at irrational points and $q^{-\alpha}/(p/q-x)$ at rational points. Thus $R_{q^\alpha}'(x)=0$ exactly when $q^\alpha|x-p/q|\to\infty$ as $p/q\to x$; the difference quotients are unbounded exactly when $\liminf_{p/q\to x}q^\alpha|x-p/q|=0$; otherwise they are bounded but the derivative does not exist. For a fraction that is not a convergent, $q^\alpha|x-p/q|\geq q^{\alpha-2}/2\to\infty$, so only the convergents matter. For them, \eqref{eq:convergent-bounds} and $q_{j+1}+q_j\leq2q_{j+1}$ give
\begin{equation}
 \frac{q_j^{\alpha-1}}{2q_{j+1}}<q_j^\alpha|x-p_j/q_j|<\frac{q_j^{\alpha-1}}{q_{j+1}}.
\end{equation}
By the recursion, $a_{j+1}q_j\leq q_{j+1}\leq(a_{j+1}+1)q_j$, so $q_{j+1}/q_j^{\alpha-1}$ and $a_{j+1}/q_j^{\alpha-2}$ differ by at most $q_j^{2-\alpha}$, which tends to $0$. Hence
\begin{equation}
 R_{q^\alpha}'(x)=0
 \quad\Longleftrightarrow\quad q_{j+1}=o(q_j^{\alpha-1})
 \quad\Longleftrightarrow\quad a_{j+1}=o(q_j^{\alpha-2}).
\end{equation}
In the same way $x\in U_{q^\alpha}$ if and only if $\limsup_j q_{j+1}/q_j^{\alpha-1}=\infty$, equivalently $\limsup_ja_{j+1}/q_j^{\alpha-2}=\infty$. Choosing the partial quotients eventually of order $q_j^{\alpha-2}/\log q_j$, $q_j^{\alpha-2}$, or $q_j^{\alpha-2}\log q_j$ makes $q_j^\alpha|x-p_j/q_j|$ of order $\log q_j$, of order one, or of order $1/\log q_j$. This gives examples of the same irrationality exponent $\alpha$ in which the derivative exists, fails with bounded difference quotients, or fails with unbounded difference quotients, respectively. The exponent is $\alpha$ in each case by the same convergent bounds and Legendre's criterion. Thus $U_g$ should not in general be identified with the entire nondifferentiability set. The difference disappears in the intersections over all powers, as follows.
\begin{equation}\label{eq:analytic}
 \Lio=\bigcap_{m\geq3}(D_m\setminus\Q)=\bigcap_{m\geq3}U_{q^m}.
\end{equation}
It follows that the Liouville numbers can be prescribed exactly by Theorem~\ref{thm:prescription}, using the closed sets $K_{q^m,k}$ over integers $m\geq3$ and $k\geq1$. This is a single test, not a sequence of tests whose individual guarantees must be combined with a further limit. In particular, for every non-Liouville irrational mean the output is eventually zero almost surely; at every Liouville mean the output oscillates almost surely. The test is computable because the defining rational intervals are uniformly enumerable.

\subsection{A full spectrum of Hausdorff dimensions}
More generally $E_s=\{x\notin\Q:\omega(x)\geq s\}$, $2<s\leq\infty$, is the intersection of $U_{q^t}$ over rational $2<t<s$. A real $s$ is lower semicomputable if $\{t\in\Q:t<s\}$ is computably enumerable, and upper semicomputable if $\{t\in\Q:t>s\}$ is computably enumerable. The union of the closed sets $K_{q^t,k}$ over admissible $t$ and positive integers $k$ is effectively $F_\sigma$ whenever $s$ is lower semicomputable or infinite, since the admissible $t$ can then be effectively enumerated. Thus $E_s$ too is an exact exceptional set. For finite $s>2$, the inclusions $W_s\subseteq E_s\subseteq W_t$ for every $2<t<s$, together with the Jarn\'{\i}k--Besicovitch theorem, give $\dimH E_s=2/s$ in every nondegenerate interval. For $s=\infty$, $E_s=\Lio$ has dimension zero.

\begin{corollary}\label{cor:dimension}
 For every real $d\in[0,1]$ and every tolerance sequence there is a measurable Cover test with a null exact exceptional set of Hausdorff dimension $d$ in every observation model with these tolerances whose parameter domain is a nondegenerate interval. If $d$ is upper semicomputable, in particular computable, the test can be chosen computable. In any fixed observation model, only countably many Hausdorff dimensions of exact exceptional sets can be attained by computable Cover tests.
\end{corollary}
\begin{proof}
 For $d=0$ use $\Lio$. For $0<d<1$, use $E_s$ with $s=2/d\in(2,\infty)$, which has dimension $d$ and a closed-set presentation. If $d$ is upper semicomputable, then $s$ is lower semicomputable and this presentation is uniformly effective. For $d=1$ take $g(q)=q^2(1+\lfloor\log_2 q\rfloor)^2$. Then $\sum_q q/g(q)<\infty$ and $W_t\subseteq U_g$ for every $t>2$, so $\dimH U_g=1$. All dimension calculations hold after intersection with any nondegenerate interval: the lower bounds follow from the local dimension of $W_t$ and the upper bounds from the global ones. At $d=0$, the Liouville set is dense and has dimension zero. Finally, there are only countably many computable tests, each with a uniquely determined exceptional set in a fixed observation model.
\end{proof}

\subsection{Algebraic means and typical irrational means}
The arithmetic descriptions of the exceptional sets have consequences that are not apparent from a bare null-set guarantee. Liouville's inequality asserts that if $x$ is algebraic irrational of degree $d$, there is a constant $c(x)>0$ such that $|x-p/q|\geq c(x)q^{-d}$. Thus $R_{q^\alpha}$ is differentiable at $x$ for $\alpha>d$, and $x$ is not in the Liouville exceptional set. Roth's theorem \citep{roth1955} gives the stronger statement that every algebraic irrational has irrationality exponent two.

\begin{corollary}\label{cor:algebraic}
For each real $\alpha>2$, the rationality test with exact exceptional set $U_{q^\alpha}$ is eventually correct almost surely at every algebraic mean. The same holds for the test with exceptional set $E_s$, $2<s\leq\infty$. These assertions apply to every finite-second-moment sampling law in Theorem~\ref{thm:prescription}.
\end{corollary}
\begin{proof}
All rational means are correctly identified by the theorem. By Roth's theorem, every algebraic irrational has irrationality exponent two. For any irrational $x$ with $\omega(x)=2$ and $2<t<\alpha$, we have $|x-p/q|\geq q^{-t}$ for all sufficiently large $q$. Thus $q^\alpha |x-p/q|\to\infty$ as $p/q\to x$, and $x\notin U_{q^\alpha}$. The assertion about $E_s$ follows directly from $\omega(x)=2$. The same conclusions therefore hold for every irrational mean of irrationality exponent two, and hence for almost every real mean, since almost no real number is very well approximable \citep[Corollary~1.5]{bugeaud2004}.
\end{proof}

\section{Inside the Liouville numbers}
\label{sec:inside}
Let $\mathcal G$ be the class of nondecreasing, positive integer-valued total computable functions with $g(q)/q^m\to\infty$ for every integer $m\geq1$. For every $g\in\mathcal G$, $U_g\subseteq\Lio$, so $U_g$ is null and has Hausdorff dimension zero, but remains comeagre. Examples include $g(q)=q^q$, iterated exponentials, and the diagonal Ackermann function. The following shows that these scales can distinguish exceptional sets even after Hausdorff dimension has reached zero.

\begin{proposition}\label{prop:strict}
 Let $g,h:\N^+\to[1,\infty)$ satisfy $g(q)/q^2\to\infty$ and $h(q)/g(q)\to\infty$. Then $U_h\subsetneq U_g$. In particular, for each $g\in\mathcal G$, $U_{g^2}\subsetneq U_g\subsetneq\Lio$.
\end{proposition}
\begin{proof}
 Inclusion is immediate. We construct $x$ through its partial quotients. Put $R(q)=\sqrt{g(q)h(q)}/q^2$, which tends to infinity. Let $a_0=0$ and $a_{j+1}=\max(1,\lfloor R(q_j)\rfloor)$ for $j\geq0$. Since $a_{j+1}\geq1$, the denominators $q_j$ tend to infinity, so $a_{j+1}=\lfloor R(q_j)\rfloor$ for all large $j$. As $q_{j+1}/q_j=a_{j+1}+q_{j-1}/q_j$ lies between $a_{j+1}$ and $a_{j+1}+1$, we get $q_{j+1}/q_j\sim R(q_j)$, that is, $q_{j+1}\sim\sqrt{g(q_j)h(q_j)}/q_j$. Both bounds in \eqref{eq:convergent-bounds} are then asymptotic to $1/\sqrt{g(q_j)h(q_j)}$. Hence $g(q_j)|x-p_j/q_j|\to0$ and $h(q_j)|x-p_j/q_j|\to\infty$. For nonconvergents, Legendre's criterion \citep[Theorem~1.8]{bugeaud2004} gives $|x-p/q|\geq1/(2q^2)$, and $h(q)/q^2\to\infty$, so $h(q)|x-p/q|\to\infty$ there too. Thus $x\in U_g\setminus U_h$. Taking $h=g^2$ gives the first strict inclusion in the particular claim. For the second, let $g\in\mathcal G$ and use $R(q)=\sqrt{g(q)}/q^2$, which tends to infinity because $g$ grows faster than every polynomial. The same argument gives $|x-p_j/q_j|\sim g(q_j)^{-1/2}$. This is eventually smaller than $q_j^{-m}$ for every $m$, so $\omega(x)=\infty$, while $g(q)|x-p/q|\to\infty$ as $p/q\to x$, both along the convergents and by Legendre's criterion. Thus $x\in\Lio\setminus U_g$.
\end{proof}

\subsection{The limiting class and its analytic interpretation}
Define the limiting class
\begin{equation}\label{eq:star}
 \Lio_*:=\bigcap_{g\in\mathcal G} U_g=\R\setminus\Bigl(\Q\cup\bigcup_{g\in\mathcal G}\bigcup_{k\geq1}K_{g,k}\Bigr).
\end{equation}
This is a countable intersection of comeagre $G_\delta$ sets, hence itself comeagre and $G_\delta$. It is contained in $\Lio$, so it is null and has Hausdorff dimension zero. Every computable $g:\N^+\to[1,\infty)$ is dominated by a member of $\mathcal G$, for instance $\bar g(q)=q^q+\max_{r\leq q}\lceil\widetilde g(r)\rceil$ with $\widetilde g(r)$ a computable rational within $1$ above $g(r)$. Hence an irrational $x$ lies in $\Lio_*$ if and only if $\liminf_{p/q\to x}g(q)|x-p/q|=0$ for every computable $g$: $\Lio_*$ consists of the irrationals approximable by rationals faster than any computable rate. By the discussion following \eqref{eq:K}, this says analytically that at every $x\in\Lio_*$, and at no other irrational, each generalized Riemann function $R_g$ with a computable denominator scale has unbounded difference quotients, that is, fails to be pointwise Lipschitz. In fact, the full family also gives an ordinary differentiability characterization:
\begin{equation}\label{eq:star-nondiff}
 \Lio_*=\bigcap_{g\in\mathcal G}\{x\in\R\setminus\Q:R_g'(x)\text{ does not exist}\}.
\end{equation}
Indeed, membership in $\Lio_*$ implies unbounded difference quotients for every $R_g$ with $g\in\mathcal G$. Conversely, if an irrational $x\notin\Lio_*$, then by \eqref{eq:K} some $g\in\mathcal G$ and $k\geq1$ satisfy $g(q)|x-p/q|\geq1/k$ for all reduced fractions. With $h=g^2\in\mathcal G$, we have $h(q)|x-p/q|\geq g(q)/k\to\infty$ as $p/q\to x$. Hence $R_h'(x)=0$. The distinction between nondifferentiability and unbounded difference quotients thus disappears at the level of the entire family. The class also admits a purely computability-theoretic description.

\subsection{An effective closed-set characterization}
\begin{lemma}\label{lem:pi01}
 An irrational $x$ belongs to $\Lio_*$ if and only if no effectively closed set disjoint from $\Q$ contains $x$. Equivalently, $\Lio_*$ is the intersection of all effectively open sets containing $\Q$, with $\Q$ removed.
\end{lemma}
\begin{proof}
 If $x\notin\Lio_*$, choose $g\in\mathcal G$ with $x\notin U_g$. By \eqref{eq:K}, $x\in K_{g,k}$ for some $k$, and $K_{g,k}$ is effectively closed and disjoint from $\Q$.

 Conversely, let $K$ be effectively closed and disjoint from $\Q$, and fix an integer $B\geq1$. For each denominator $q$, there are finitely many $p/q\in[-B-1,B+1]$. For each of these rationals, search the enumeration of rational open intervals whose union is $\R\setminus K$ until an interval containing it is found; the search terminates because $K\cap\Q=\varnothing$. Take a positive rational $b_q\leq1$ smaller than all the resulting distances to interval endpoints. For $x\in K\cap[-B,B]$ we then have $|x-p/q|\geq b_q$ for every reduced $p/q$, including those outside the enlarged interval. Put $g_{K,B}(q)=q^q+\max_{r\leq q}\lceil1/b_r\rceil$. Then $g_{K,B}\in\mathcal G$ and $g_{K,B}(q)|x-p/q|\geq1$ for all $x\in K\cap[-B,B]$ and all $p/q$, so $K\cap[-B,B]$ is disjoint from $U_{g_{K,B}}\supseteq\Lio_*$. Taking the union over $B$ shows $K\cap\Lio_*=\varnothing$.
\end{proof}

\subsection{Computability and randomness}\label{sec:computability-randomness}
Let $\Comp$ and $\MLR$ denote the computable and Martin-L\"of-random reals, respectively. A Martin-L\"of test is a uniformly effectively open sequence $(V_m)_{m\geq1}$ with $\lambda(V_m)\leq2^{-m}$; a real is Martin-L\"of random if it lies in no intersection $\bigcap_m V_m$ of such a test (see \citealp{downeyHirschfeldt2010}).

\begin{proposition}\label{prop:noncomp}
 $\Lio_*\subsetneq\Lio\setminus\Comp\subsetneq\Lio\subsetneq\MLR^c$. For every $g\in\mathcal G$, $U_g$ contains computable Liouville numbers.
\end{proposition}
\begin{proof}
 We prove the inclusions from left to right, and the second statement along the way.

 \emph{$\Lio_*\subseteq\Lio\setminus\Comp$.} The function $g(q)=q^q$ belongs to $\mathcal G$. If $x\in\Lio_*$, then $x\in U_g$, so $|x-p/q|<q^{-q}$ for infinitely many reduced fractions $p/q$. Hence $\omega(x)=\infty$ and $x\in\Lio$. If $x$ is a computable irrational, then $\{x\}$ is effectively closed. Indeed, a rational interval $(a,b)$ with $b<x$ or $a>x$ is recognized as such by some rational approximation of $x$, so these intervals can be enumerated, and their union is $\R\setminus\{x\}$. Since $\{x\}$ is disjoint from $\Q$, Lemma~\ref{lem:pi01} gives $x\notin\Lio_*$.

 \emph{Computable Liouville numbers in $U_g$.} Let $g\in\mathcal G$. We construct $x$ through its partial quotients. Since $q_{j+1}=a_{j+1}q_j+q_{j-1}$, the choice of $a_{j+1}$ makes the next denominator as large as desired, and the upper bound in \eqref{eq:convergent-bounds} then makes $p_j/q_j$ as close to $x$ as desired. Let $a_{j+1}$ be the least positive integer with $q_{j+1}>\max(q_j^j,jg(q_j)/q_j)$. This choice is computable, and $|x-p_j/q_j|<1/(q_jq_{j+1})<\min(q_j^{-j-1},1/(jg(q_j)))$. Hence $x$ is a computable Liouville number in $U_g$. In particular, $\Lio\setminus\Comp\neq\Lio$.

 \emph{$\Lio_*\neq\Lio\setminus\Comp$.} We need a noncomputable Liouville number whose partial quotients are not much larger than needed. Take $a_0=0$, $a_1=2$, and encode a noncomputable binary sequence $(b_j)$ in the partial quotients $a_{j+1}=q_j^j+b_j$ for $j\geq1$. The resulting irrational $x$ is noncomputable. Indeed, the partial quotients of a computable irrational are computable: each $x_j$ is irrational, so $\lfloor x_j\rfloor$ can be found from rational approximations of $x_j$, and $x_{j+1}=1/(x_j-a_j)$ is again computable. Here the partial quotients would give $b_j=a_{j+1}-q_j^j$. It is Liouville, since $q_{j+1}\geq a_{j+1}q_j\geq q_j^{j+1}$ and so $|x-p_j/q_j|<q_j^{-j-2}$ by \eqref{eq:convergent-bounds}. On the other hand $q_j\geq j+1$ and $q_{j+1}+q_j\leq(a_{j+1}+2)q_j\leq4q_j^{j+1}$, so the lower bound in \eqref{eq:convergent-bounds} gives $|x-p_j/q_j|>1/(4q_j^{j+2})\geq1/(4q_j^{q_j+1})$. Every reduced fraction $p/q$ that is not a convergent satisfies $|x-p/q|\geq1/(2q^2)$ by Legendre's criterion. Hence $g(q)|x-p/q|\to\infty$ as $p/q\to x$ for $g(q)=q^{q+3}$, which belongs to $\mathcal G$. So $x\notin U_g$, and $x\notin\Lio_*$.

 \emph{$\Lio\subsetneq\MLR^c$.} Martin-L\"of random reals have irrationality exponent 2 \citep[Corollary~3.4]{caludeStaiger2018}, so no Liouville number is Martin-L\"of random. The inclusion is strict because rational numbers are neither Martin-L\"of random nor Liouville numbers.
\end{proof}

The strict inclusions also explain why replacing the Liouville exceptional set by just the noncomputable Liouville numbers is not an automatic consequence of increasing the approximation scale. For each individual computable scale there are computable reals with even better rational approximations. Passing to all total computable scales eliminates those reals, but the family of total computable functions cannot itself be uniformly enumerated. The class $\Lio_*$ is not an effectively presented dense $G_\delta$: the effective Baire construction in a uniformly given sequence of dense effectively open sets would produce a computable member. This is the basis for the statistical distinction in the next section.

\section{Unavoidable exceptional sets in rationality testing}
\label{sec:computable}
We use two observation models. In the coin model, $\Theta=[0,1]$ and the observations are exact ($\varepsilon_i=0$). In the Gaussian model, $X_i\sim\mathcal N(\mu,1)$, $\Theta=\R$, and the readouts are dyadic, $\widetilde X_i=2^{-i}\lfloor2^iX_i\rfloor$. Appendix~\ref{sec:models} shows that in both models the probability of any event determined by the first $n$ readouts is $n$-Lipschitz in the mean, by \eqref{eq:finite-tv}, and that it is computable uniformly in $n$ and a Cauchy name for the mean when the event is decidable from these readouts.

\subsection{Which sets admit almost-sure oscillation?}
Theorem~\ref{thm:prescription} prescribes almost-sure oscillation on a given exceptional set. The next theorem determines which sets can occur. Since the test must oscillate at every parameter outside the two hypotheses, the hypotheses cannot be enlarged as in the criterion of \citet{demboPeres1994}, and the set of correctly rejected means must itself be an $F_\sigma$ set. Write $Q_\Theta=\Q\cap\Theta$. A set is effectively open relative to $\Theta$ if it is of the form $\Theta\cap V$, where $V$ is effectively open in $\R$. An effective relative $G_\delta$ is a set of the form $\Theta\cap\bigcap_{m\geq1}V_m$, where $(V_m)_{m\geq1}$ is uniformly effectively open.

\begin{theorem}\label{thm:oscillation}
Let $\Theta$ be closed in $\R$, suppose $\mu\mapsto P_\mu^{(1)}$ is continuous in total variation, and let $E\subseteq\Theta\setminus Q_\Theta$. There is a measurable test satisfying \eqref{eq:trichotomy} on $\Theta$ with exceptional set $E$ if and only if $Q_\Theta\cup E$ is a relative $G_\delta$. In the coin and Gaussian models, there is a computable test satisfying this trichotomy if and only if $Q_\Theta\cup E$ is an effective relative $G_\delta$.
\end{theorem}
\begin{proof}
Suppose first that a test satisfies \eqref{eq:trichotomy}. For $1\leq m\leq N$ let $B_{m,N}$ be the event that $F_n=1$ for some $m\leq n\leq N$; it depends only on the first $N$ observations. As $N$ increases, $B_{m,N}$ increases to the event $A_m$ that $F_n=1$ for some $n\geq m$, so $\sup_{N\geq m}\Pr_\mu(B_{m,N})=\Pr_\mu(A_m)$. As $m$ increases, $A_m$ decreases to the event that $F_n=1$ for infinitely many $n$. By the trichotomy, this event has probability one on $Q_\Theta\cup E$, where the test accepts eventually or oscillates, and probability zero elsewhere, where it rejects eventually. Hence $\Pr_\mu(A_m)=1$ for every $m$ if $\mu\in Q_\Theta\cup E$, and $\Pr_\mu(A_m)\to0$ otherwise. So $\mu\in Q_\Theta\cup E$ if and only if for every $m$ some $N\geq m$ has $\Pr_\mu(B_{m,N})>1/2$, that is,
\begin{equation}\label{eq:coin-block}
 Q_\Theta\cup E=\bigcap_{m\geq1}\bigcup_{N\geq m}
 \{\mu\in\Theta:\Pr_\mu(B_{m,N})>1/2\}.
\end{equation}
Any threshold in $(0,1)$ could replace $1/2$. Each set in braces is relatively open, since $\Pr_\mu(B_{m,N})$ is continuous in $\mu$ by \eqref{eq:finite-tv}. Hence $Q_\Theta\cup E$ is a relative $G_\delta$. For a computable test in either of the two specified models, the block event is decidable from the first $N$ readouts. Its probability is computable and $N$-Lipschitz. Enumerating rational intervals on which the strict inequality is certified by this bound gives relative effective openness, uniformly in $m,N$.

Conversely, write $\Theta\setminus(Q_\Theta\cup E)=\bigcup_i K_i$ with each $K_i$ relatively closed. Since $\Theta$ is closed, the $K_i$ are closed in $\R$, and each misses $\Q$. Applying Theorem~\ref{thm:prescription} and restricting to $\Theta$ gives exactly the required trichotomy. In the effective case write $Q_\Theta\cup E=\Theta\cap\bigcap_iV_i$ with $(V_i)$ uniformly effectively open, and take $K_i=\Theta\setminus V_i$, so that $\R\setminus K_i=V_i\cup(\R\setminus\Theta)$. For $\Theta=\R$ the enumerations of rational open intervals for the $V_i$ already give these sets. For $\Theta=[0,1]$, adding the rational intervals $(-k,0)$ and $(1,k)$, $k\geq2$, gives enumerations of rational open intervals whose unions are the sets $\R\setminus K_i$, uniformly in $i$. The computable part of Theorem~\ref{thm:prescription} now applies.
\end{proof}

Theorem~\ref{thm:oscillation} is related to \citet[Theorem~4.2]{geninKelly2017}. For feasible methods, they show that a hypothesis is verifiable in the limit, in probability or almost surely, if and only if it is a countable union of closed sets in their weak topology. Here the corresponding set is $\Theta\setminus(Q_\Theta\cup E)$, on which the test rejects eventually. Theorem~\ref{thm:oscillation} adds the exact trichotomy, with almost-sure oscillation on $E$, under total-variation continuity of $\mu\mapsto P^{(1)}_\mu$, and the effective version in the coin and Gaussian models.

If $\Theta$ is a nondegenerate interval, then $Q_\Theta\cup E$ is a dense relative $G_\delta$, so $E$ is comeagre in $\Theta$. Proposition~\ref{prop:category} gives the same conclusion for the exceptional set of every rationality test, whether or not it oscillates there. The trichotomy also requires the probability of infinitely many acceptances to be zero or one; the definition of $E(F)$ alone allows a positive probability of failure strictly less than one.

\subsection{The intersection over computable tests}
Following the construction of closed separators in \citet[proof of Theorem~1, part (i.2)]{demboPeres1994}, for $m\geq1$ and rational $0<c<1$ put
\begin{equation}\label{eq:closed}
 H_{m,c}=\bigcap_{n\geq m}\{\mu\in\Theta:P_n(\mu)\leq c\}.
\end{equation}
These sets are closed, since each $P_n$ is continuous by \eqref{eq:finite-tv}. They are also uniformly effectively closed, because in both models $P_n(\mu)$ is computable uniformly in $n$ and a Cauchy name for $\mu$, and it is $n$-Lipschitz in $\mu$ (Appendix~\ref{sec:models}). For each $n\geq m$ enumerate rational open intervals on which $P_n>c$, using certified lower bounds at rational centers and the Lipschitz constant $n$. Every point with $P_n>c$ is covered by some such interval. For the coin, closedness is relative to $[0,1]$; adding the rational intervals $(-k,0)$ and $(1,k)$, $k\geq2$, to the enumerated ones gives an enumeration of rational open intervals whose union is $\R\setminus H_{m,c}$. Thus $H_{m,c}$ is effectively closed in $\R$ in either model. For a rationality test, bounded convergence gives $P_n(r)\to1$ at every rational $r\in\Theta$, so $H_{m,c}$ misses every rational and Lemma~\ref{lem:pi01} applies. Without such a computable presentation of $\mu\mapsto P_\mu$, the sets $H_{m,c}$ are still closed, but they need not be effectively closed, and Lemma~\ref{lem:pi01} need not apply.

\begin{theorem}\label{thm:unavoidable}
 In either model, let $\mathcal T$ be the class of computable rationality tests, let $\mathcal T_C\subseteq\mathcal T$ be the computable Cover rationality tests, and let $E(F)$ denote the exceptional set of $F$. Then
 \begin{equation}\label{eq:intersection}
  \bigcap_{F\in\mathcal T} E(F)=\bigcap_{F\in\mathcal T_C} E(F)=\Lio_*\cap\Theta.
 \end{equation}
 Moreover, at every $\mu\in\Lio_*\cap\Theta$ every $F\in\mathcal T$ makes infinitely many errors almost surely. Every uniformly computable sequence in $\mathcal T$ has a common computable Liouville mean at which each test errs infinitely often almost surely. Hence no such test realizes $\Lio_*\cap\Theta$ exactly.
\end{theorem}
\begin{proof}
 Let $F\in\mathcal T$. Each $H_{m,c}$ in \eqref{eq:closed} is effectively closed and disjoint from $\Q$, so by Lemma~\ref{lem:pi01} it misses $\Lio_*$. As this holds for every rational $0<c<1$, $\limsup_n P_n(\mu)=1$ for $\mu\in\Lio_*\cap\Theta$. Taking a subsequence with $P_{n_k}(\mu)>1-2^{-k}$, Borel--Cantelli gives $F_n=1$ infinitely often almost surely. In particular, $\Lio_*\cap\Theta\subseteq\bigcap_{\mathcal T}E(F)\subseteq\bigcap_{\mathcal T_C}E(F)$. Conversely, each $U_g$ with $g\in\mathcal G$ is null and, by Theorem~\ref{thm:prescription}, $U_g\cap\Theta$ is the exact exceptional set of some $F\in\mathcal T_C$; this gives \eqref{eq:intersection}.

 For the common exceptional mean, let $(F^{(i)})_{i\geq1}$ be uniformly computable, and write $P_n^{(i)}$ for its acceptance probabilities. Construct nested nonempty closed rational intervals $J_k$, starting with $J_0=[0,1]\subseteq\Theta$ and $n_0=0$, and increasing sample sizes $n_k$. At stage $k$ choose a rational $r_k=p_k/q_k$ in lowest terms in the interior of $J_{k-1}$ with $q_k\geq k+2$, avoiding the first $k$ rationals in a fixed enumeration. By dovetailed effective search find $n_k>n_{k-1}$ with $P_{n_k}^{(i)}(r_k)>1-2^{-k-2}$ for all $i\leq k$, using convergence to 1 and the fact that $P_n^{(i)}(r)$ is computable uniformly in $i$, $n$ and $r$, by Appendix~\ref{sec:models} applied to the uniformly computable sequence of tests. Choose a nondegenerate closed rational interval $J_k$ inside the interior of $J_{k-1}$ and strictly within distance $\min(q_k^{-k},2^{-k-2}/n_k)$ of $r_k$, excluding the first $k$ rationals and of diameter at most $2^{-k}$. The unique point $x\in\bigcap_k J_k$ is computable, irrational and Liouville. The total variation bound ensures $P_{n_k}^{(i)}(x)>1-2^{-k-1}$ for $i\leq k$. For each $i$, Borel--Cantelli implies $F_{n_k}^{(i)}=1$ eventually almost surely at $x$, so every test makes infinitely many errors there. As $x$ is computable, Proposition~\ref{prop:noncomp} excludes it from $\Lio_*$.
\end{proof}

\subsection{Nonattainment}
A measurable test attains the intersection in \eqref{eq:intersection}, but no computable test does. The set $Q_\Theta\cup(\Lio_*\cap\Theta)$ is a relative $G_\delta$ by \eqref{eq:star}, so by Theorem~\ref{thm:oscillation} a measurable test can oscillate precisely on $\Lio_*\cap\Theta$ and be eventually correct elsewhere; the countable closed-set union in \eqref{eq:star} has no uniform effective enumeration. Indeed, $Q_\Theta\cup(\Lio_*\cap\Theta)$ is not an effective relative $G_\delta$. Otherwise the effective Baire construction, applied while avoiding the rationals, would produce a computable irrational in $\Lio_*$, contrary to Proposition~\ref{prop:noncomp}. So Theorem~\ref{thm:oscillation} already excludes a computable test that oscillates exactly on $\Lio_*\cap\Theta$. Theorem~\ref{thm:unavoidable} gives more: every computable rationality test, and every uniformly computable sequence of them, has a common exceptional mean that is a computable Liouville number, and so lies outside $\Lio_*$.

In either model, there is no inclusion-minimal exceptional set among computable rationality tests (or among computable Cover rationality tests). Given such a test $F$, take a computable Liouville mean $x\in E(F)$ from Theorem~\ref{thm:unavoidable}. At stage $j$ approximate $x$ by a rational $z_j$ within $1/j$. Override $F$ with 0 when $\operatorname{dist}(z_j,I_j)\leq1/j$, holding the override condition until the next stage. Whenever it is inactive, use the original $F_n$ at each time $n$. Almost surely the override is eventually active at $x$ and eventually inactive elsewhere, so the new exceptional set is $E(F)\setminus\{x\}$. The override is computable by rational comparisons and preserves correctness at rational means; if $F$ is a Cover rationality test, the modified test also has a null exceptional set.

Since the coin is one of the laws with finite second moment, a computable test required to be correct at all rational means for all such laws cannot be correct at every computable irrational for all such laws.

\subsection{Returning to the physical-constants question}
In the coin and Gaussian models, $\Lio_*\cap\Theta$ consists precisely of the irrational means that are \emph{effectively statistically inseparable from the rationals}, in the sense of almost-sure eventual correctness; all of them are transcendental. Every individual irrational mean can be separated from all rational means by a measurable test, by adjoining its singleton to the closed alternatives in Theorem~\ref{thm:prescription}, but no computable rationality test does so at any point of $\Lio_*\cap\Theta$.

Theorem~\ref{thm:unavoidable} thus separates two quantifier orders. For every individual mean $\mu\in\Theta\setminus\Lio_*$ there exists a computable Cover test that is almost surely eventually correct at $\mu$ and all rational means. This includes every computable irrational, however rapidly it is approximable by rationals. Indeed, an effectively closed singleton containing that irrational may be adjoined to the closed hypotheses, or one may use the effective approximation-scale construction. On the other hand, in either model there is no computable rationality test that is correct at every computable mean. More strongly, there is no uniformly computable sequence of rationality tests such that every computable mean is correctly classified by at least one of them: every such sequence has a common computable Liouville exceptional mean. Effective statistical inseparability is therefore a strictly stronger property than transcendence, noncomputability, or even the Liouville property.

The first statement is existential and does not give a way of selecting a successful test from noisy data alone. The second rules out a universal inference procedure even under the promise that the unknown mean is computable. If the physical theory supplies an algebraic candidate or a known bound on the irrationality exponent, the earlier results give a single procedure valid over that restricted class. Without such prior information, the mere computability of a physical parameter is not sufficient to remove exceptional means uniformly. These statements concern the idealized repeated-observation models, not the numerical value or actual computability of any physical constant. Nor does almost-sure eventual correctness provide a finite-time certificate of an exact physical identity.

\section{Discussion}
The Liouville numbers can be the exact set of oscillation for a single computable test. Faster approximation scales give strictly smaller exceptional sets of the same Hausdorff dimension zero. In the coin and Gaussian models, the exceptional sets of all computable rationality tests intersect in $\Lio_*\cap\Theta$; a measurable test attains this intersection, but no computable test does.

\subsection*{Rates on the complement}
How does the prescribed exceptional set affect the tail of the time of the last error? For example, a lower bound on $|\mu-p/q|$ at each denominator gives more information than the assumption that $\mu$ is non-Liouville. Under specified concentration assumptions, what bounds on the time of the last error follow from such separation? In the coin and Gaussian experiments, continuity of each finite-stage acceptance probability precludes uniform error decay over two dense sets of means requiring opposite decisions. A quantitative comparison must therefore account for the parameter or restrict the hypotheses.

\begin{appendix}
\section{The coin and Gaussian models}\label{sec:models}
This appendix collects the properties of the two models of Section~\ref{sec:computable} that the computable arguments use. For Cover's coin, $\Theta=[0,1]$ and the observations are exact ($\varepsilon_i=0$). For a computable test, $P_n(\mu)=\sum_wF(w)\mu^{|w|_1}(1-\mu)^{n-|w|_1}$, the sum over binary strings $w$ of length $n$ with $|w|_1$ ones, is a polynomial with integer coefficients computable from $n$. In the Gaussian experiment we take $X_i\sim\mathcal N(\mu,1)$, $\Theta=\R$ and dyadic readouts $\widetilde X_i=2^{-i}\lfloor2^iX_i\rfloor$.

\begin{lemma}\label{lem:gauss-computable}
 In the Gaussian model, let $(F^{(i)})_{i\geq1}$ be uniformly computable tests. Then $P^{(i)}_n(\mu)=\Pr_\mu(F^{(i)}_n=1)$ is computable uniformly in $i$, $n$ and a Cauchy name for $\mu$.
\end{lemma}
\begin{proof}
 Given $i$, $n$, a Cauchy name for $\mu$ and $s\geq1$, we compute $P^{(i)}_n(\mu)$ within $2^{-s}$. From the name find a rational $A\geq|\mu|$, and then an integer $M\geq A+1$ with $2ne^{-(M-A)^2/2}<2^{-s-1}$. Since $1-\Phi(t)\leq e^{-t^2/2}$ for $t\geq1$, the event that $|X_l|\geq M$ for some $l\leq n$ has probability less than $2^{-s-1}$. Outside this event, $\widetilde X_l=k_l2^{-l}$ with integers $-M2^l\leq k_l<M2^l$, so the readout string ranges over a finite set $\mathcal W$. For each $w=(k_12^{-1},\ldots,k_n2^{-n})\in\mathcal W$ evaluate $F^{(i)}(w)$, and approximate
 \begin{equation}
  \Pr_\mu\bigl((\widetilde X_1,\ldots,\widetilde X_n)=w\bigr)=\prod_{l=1}^n\bigl(\Phi((k_l+1)2^{-l}-\mu)-\Phi(k_l2^{-l}-\mu)\bigr)
 \end{equation}
 within $2^{-s-1}/|\mathcal W|$, using the computability of $\Phi$. The sum of these approximations over the $w$ with $F^{(i)}(w)=1$ is within $2^{-s}$ of $P^{(i)}_n(\mu)$.
\end{proof}

Let $B$ be an event determined by the first $n$ observations or their readouts. Since the readout rule is parameter-independent, the first inequality below follows from contraction of total variation under Markov kernels:
\begin{equation}\label{eq:finite-tv}
 |\Pr_x(B)-\Pr_y(B)|\leq\|(P_x^{(1)})^{\otimes n}-(P_y^{(1)})^{\otimes n}\|_{\rm TV}
 \leq n\|P_x^{(1)}-P_y^{(1)}\|_{\rm TV},
\end{equation}
where $\|P-Q\|_{\rm TV}=\sup_A|P(A)-Q(A)|$. For the second inequality, write $P=P_x^{(1)}$ and $Q=P_y^{(1)}$. The product laws telescope,
\begin{equation}
 P^{\otimes n}-Q^{\otimes n}=\sum_{k=1}^{n}P^{\otimes(k-1)}\otimes(P-Q)\otimes Q^{\otimes(n-k)},
\end{equation}
and each term has total variation at most $\|P-Q\|_{\rm TV}$, because the other factors are probability measures.

It remains to bound the one-observation distance. For a coin, the two laws differ only in the probability of heads, so $\|P_x^{(1)}-P_y^{(1)}\|_{\rm TV}=|x-y|$. For the Gaussian, let $x>y$ and let $\varphi$ and $\Phi$ be the standard normal density and distribution function. The density of $\mathcal N(x,1)$ exceeds that of $\mathcal N(y,1)$ exactly to the right of the midpoint $(x+y)/2$, so the supremum is attained on that half-line and
\begin{equation}
 \|P_x^{(1)}-P_y^{(1)}\|_{\rm TV}=\Phi\Big(\frac{x-y}2\Big)-\Phi\Big(-\frac{x-y}2\Big)=\int_{-(x-y)/2}^{(x-y)/2}\varphi(u)\,du\leq\frac{x-y}{\sqrt{2\pi}},
\end{equation}
since $\varphi\leq1/\sqrt{2\pi}$. Thus, by \eqref{eq:finite-tv}, the probability of any event determined by the first $n$ readouts is $n$-Lipschitz in the mean in both models. If the event is decidable from these readouts, its probability is uniformly computable by the same arguments as for $P_n$.

\section{The category obstruction}\label{sec:category}
We give a version of the coin result of \citet[Theorem~2]{koplowitzSteifNerman1995} for the models of Section~\ref{sec:construction}. See also \citet[Section~2]{wuSanthanam2024}.

\begin{appprop}\label{prop:category}
Suppose $\Theta$ is a nondegenerate interval and $\mu\mapsto P_\mu^{(1)}$ is continuous in total variation. For every measurable rationality test $F$, the set of irrational $\mu\in\Theta$ at which $F$ makes infinitely many errors almost surely is comeagre in $\Theta$. In particular, $E(F)$ is comeagre in $\Theta$.
\end{appprop}
\begin{proof}
Each $P_n$ is continuous by \eqref{eq:finite-tv}, and $P_n(r)\to1$ at every rational $r\in\Theta$ by bounded convergence. Thus the closed sets $H_{m,c}$ of \eqref{eq:closed} miss the dense set of rationals and are nowhere dense. Removing their countable union and the rationals leaves a comeagre set on which $\limsup_nP_n(\mu)=1$. At each such $\mu$ choose an increasing sequence $n_k$ with $P_{n_k}(\mu)>1-2^{-k}$. By Borel--Cantelli, $F_{n_k}=1$ for all large $k$ almost surely. These decisions are errors since $\mu$ is irrational.
\end{proof}

Infinitely many errors can also arise through convergence to the wrong decision. The record rule of Theorem~\ref{thm:prescription} forces both decisions to recur on the prescribed exceptional set.

\emph{Examples.}
The coin and Gaussian models satisfy the hypothesis by Appendix~\ref{sec:models}. More generally, consider a location family with densities $f(\cdot-\mu)$, where the noise has mean zero and finite second moment. Continuity of translations in $L^1(\R)$ gives continuity in total variation. If $f$ has bounded variation, its distributional derivative $Df$ is a finite signed measure and
\begin{equation}
 \|f(\cdot-h)-f\|_1\leq |h|\,|Df|(\R).
\end{equation}
For $h>0$, bound the absolute difference almost everywhere by $|Df|((x-h,x])$ and integrate using Tonelli's theorem. Negative $h$ follows by translation. Thus \eqref{eq:finite-tv} gives $|P_n(x)-P_n(y)|\leq nL|x-y|$ with $L=|Df|(\R)/2$. This applies to Gaussian, Laplace and uniform location families.

The continuity assumption matters. If $X_1=\mu$ almost surely and the raw observation is available, the measurable decision $\ind_\Q(X_1)$ is correct after a single observation at every mean. Distinct point masses have total variation distance one.
\end{appendix}

\begin{acks}[Acknowledgments]
The author used Claude (Anthropic) and ChatGPT (OpenAI) to explore ideas, develop proofs of several results, draft and revise the exposition, check proofs and references, and assess the organization of the paper. The idea of relating the exceptional sets in Cover's problem to generalized Riemann functions is the author's. The author is responsible for the mathematical results, references and final text.
\end{acks}
\begin{funding}
This research was partially supported by ISF grant 2197/22.
\end{funding}
% bibliography inlined from the .bbl for arXiv

\end{document}